\documentclass[a4paper,12pt]{article}
\usepackage[top=3cm,bottom=3cm,left=2.5cm,right=2.5cm]{geometry}
\usepackage{tikz,xcolor}
\usepackage{caption,subcaption}
\usepackage{amsmath,amsfonts,amsthm,amssymb,mathrsfs}
\usepackage{graphicx,enumerate,float,placeins}
\usepackage{mathtools}
\usepackage[colorlinks=true,anchorcolor=blue,filecolor=blue,linkcolor=blue,urlcolor=blue,citecolor=blue]{hyperref}
\usepackage{cite,needspace}
\allowdisplaybreaks[4]
\newtheorem{theorem}{Theorem}
\newtheorem{lemma}{Lemma}
\newtheorem{corollary}{Corollary}
\newtheorem{claim}{Claim}

\newcommand{\KK}{\mathcal K}
\begin{document}
\title{\textbf{The largest eigenvalue of $\mathcal{K}_{s,t}^{-}$-free unbalanced signed graphs}}
\author{
Yongang Wang{\footnotesize $^{a}$}\footnote{Corresponding author. Email: yongang\_wang@163.com}, 
 Francesco Belardo{\footnotesize $^{b}$}
\\[2mm]
{\footnotesize $^{a}$}\small School of Mathematics, China University of Mining and Technology,\\
\small Xuzhou 221116, P.R. China\\
{\footnotesize $^{b}$}\small Department of Mathematics and Applications ``R. Caccioppoli'',\\
\small University of Naples Federico II, Italy
\\
}

\date{}
\maketitle
\noindent\textbf{Abstract.}
Let $\KK_{s,t}^-$ be the family of all unbalanced signed graphs with underlying graph $K_{s,t}$, where $2\leq s\leq t$. We determine the maximum index of $\KK_{s,t}^-$-free unbalanced signed graphs of order $n$ when $s=2$ and $n\geq5$, and when $s\geq3$ and $n\geq2s+2t-6$. In each case, the extremal signed graph is unique up to switching isomorphism. For $s=2$, it is obtained from an all-positive complete graph of order $n-2$ by adding two vertices joined by a negative edge, each joined positively to the same $\min\{t-1,n-2\}$ vertices of the complete graph and to no others. For $s\geq3$, it is obtained from an all-positive complete graph of order $n-1$ by adding a vertex incident with one negative edge and $s-2$ positive edges. In particular, for fixed $n$ and $s\geq3$, both the maximum index and the extremal signed graph are independent of $t$ whenever $s\leq t$ and $n\geq2s+2t-6$.

\begin{flushleft}
\end{flushleft}

\section{Introduction}
All graphs considered in this paper are finite,
simple and undirected.
The classical Tur\'an problem asks for the maximum
number of edges in a graph of given order that
contains no copy of a prescribed graph.
The spectral Tur\'an problem is a natural counterpart
of the classical Tur\'an problem, in which the
number of edges is replaced by the adjacency
spectral radius.
Nikiforov \cite{NikiKr} established a spectral
analogue of Tur\'an's theorem \cite{Turan}.
When the forbidden graph is a complete bipartite
graph, the spectral Tur\'an problem is closely
related to the classical Zarankiewicz problem;
see, for example, Babai and Guiduli \cite{1Babai},
Nikiforov \cite{NikiforovBipartite},
and Zhai and Wang \cite{zhaiC4}.
In this paper, we investigate a signed version
of the spectral Tur\'an problem in which the
forbidden configurations are unbalanced signed
complete bipartite graphs.

A signed graph $\Gamma=(G,\sigma)$ consists of an underlying graph $G$ and a signature $\sigma:E(G)\to\{-1,1\}$. The sign of a cycle is the product of the signs of its edges. A signed graph is balanced if every cycle is positive, and unbalanced otherwise. We denote the all-positive and all-negative signings of $G$ by $(G,+)$ and $(G,-)$, respectively. For the theory of balance and signed graphs, see Harary \cite{Harary}, Acharya \cite{cycle} and Zaslavsky \cite{treepositive}.

The adjacency matrix $A(\Gamma)=(a_{ij})$ is the real symmetric matrix with $a_{ij}=\sigma(ij)$ if $ij\in E(G)$ and $a_{ij}=0$ otherwise. Write $\lambda_1(\Gamma)\geq\cdots\geq\lambda_n(\Gamma)$ for its eigenvalues. The largest eigenvalue $\lambda_1(\Gamma)$ is called the index, whereas the spectral radius is $\rho(\Gamma)=\max\{\lambda_1(\Gamma),-\lambda_n(\Gamma)\}$. For an overview of problems in the spectral theory of signed graphs, see Belardo et al.\ \cite{open}.

Switching with respect to a vertex set reverses the signs of edges with exactly one endpoint in that set. It preserves the sign of every cycle and the adjacency spectrum. Two signatures on the same graph are switching equivalent if one is obtained from the other by switching. Two signed graphs are switching isomorphic if one is isomorphic to a switching of the other. A signed subgraph inherits its edge signs, and copies of forbidden graphs need not be induced.

The spectral extremal theory of signed graphs has developed along several related directions. Koledin and Stani\'c \cite{connectedindex} studied connected signed graphs of given order, size and number of negative edges with maximum index. Ghorbani and Majidi \cite{maxindex} and Akbari et al.\ \cite{kedge} studied related problems for signed graphs and signed complete graphs. Akbari et al.\ \cite{unicyclic} characterized the extremal index in unbalanced signed unicyclic graphs. Stani\'c \cite{Stan} studied the behavior of the index under perturbations of edges and signs. Brunetti and Stani\'c \cite{unbalancedindex} determined the connected unbalanced signed graphs of given order attaining the extremal index or spectral radius. Kannan and Pragada \cite{signedturan} established signed spectral analogues of Tur\'an-type inequalities involving balanced cliques. Such inequalities and the study of unbalanced forbidden configurations are complementary: the former use the presence or absence of balanced subgraphs, while the latter ask how an unbalanced graph of large index must contain particular negative structures.

For forbidden unbalanced signed subgraphs, Wang, Hou and Li \cite{C3free} studied the edge and spectral extremal problems for signed graphs without negative triangles. Chen and Yuan \cite{K4free} and Wang \cite{WYA} investigated unbalanced signings of $K_4$ and $K_5$, respectively. Xiong and Hou \cite{XZ} extended the index problem to forbidden unbalanced complete graphs of general order, under the hypotheses of their theorem. Related work by Wang, Peng and Hou \cite{WangPengHou} concerns the maximum index of unbalanced signed graphs of prescribed size rather than prescribed order. Yang, Li and Chen \cite{YangLiChen} subsequently studied the prescribed-size problem with negative $4$-cycles forbidden. These results motivate the study of precise extremal structures for other forbidden graph families.

Let $K_{s,t}$ denote the complete bipartite graph with partite sets of sizes $s$ and $t$. For $2\leq s\leq t$, let $\KK_{s,t}^-$ be the family of all unbalanced signed graphs whose underlying graph is $K_{s,t}$. A signed graph is $\KK_{s,t}^-$-free if it contains no member of this family. This property is switching invariant and is preserved by edge deletion. Since $(K_n,+)$ is admissible in the absence of an unbalancedness requirement, we restrict attention to unbalanced signed graphs. We do not impose connectedness. Furthermore, $(K_n,-)$ is unbalanced for $n\geq3$ and is $\KK_{s,t}^-$-free because every cycle of a bipartite graph is even. Since the absolute row sums of $A(\Gamma)$ are at most $n-1$, its spectral radius cannot exceed $n-1$. Thus the maximum spectral radius in this class is $n-1$, and we focus on the index.

For complete bipartite forbidden graphs, Wang and Lin \cite{WangLin} determined the maximum index and the unique extremal graph for $s=t=2$ (the negative $4$-cycle case) when $n\geq5$. Qin and Li \cite{QinLiK33} obtained the sharp bound $n-2$ and the equality characterization for $s=t=3$ and $n\geq7$.  We treat the range $3\leq t\leq n-2$ for $s=2$ and then investigate the general case $s\geq3$.

\begin{figure}[htbp]
\centering
\begin{tikzpicture}[scale=.95,every node/.style={font=\small}]
% All 15 edges of each six-vertex clique are explicitly drawn by the loops.
\foreach \i in {1,...,6}{\coordinate (a\i) at ({120-60*(\i-1)}:1.45);}
\foreach \i in {1,...,6}{\foreach \j in {1,...,6}{\ifnum\i<\j\relax\draw[black,line width=.5pt] (a\i)--(a\j);\fi}}
\coordinate (u) at (-1.1,2.35); \coordinate (v) at (1.1,2.35);
\foreach \i in {1,2}{\draw[black,line width=.65pt] (u)--(a\i);\draw[black,line width=.65pt] (v)--(a\i);}
\draw[red,line width=1.15pt] (u)--(v);
\foreach \i in {1,...,6}{\fill[black] (a\i) circle (2pt);}
\fill[black] (u) circle (2pt) node[above] {$u$}; \fill[black] (v) circle (2pt) node[above] {$v$};
\node at (0,-1.95) {$(a)\ \Theta_{8,3}$};
\begin{scope}[xshift=5.5cm]
\foreach \i in {1,...,6}{\coordinate (b\i) at ({120-60*(\i-1)}:1.45);}
\foreach \i in {1,...,6}{\foreach \j in {1,...,6}{\ifnum\i<\j\relax\draw[black,line width=.5pt] (b\i)--(b\j);\fi}}
\coordinate (w) at (0,2.35);
\draw[red,line width=1.15pt] (w)--(b1);
\draw[black,line width=.65pt] (w)--(b2);
\foreach \i in {1,...,6}{\fill[black] (b\i) circle (2pt);}
\fill[black] (w) circle (2pt) node[above] {$u$};
\node[above left] at (b1) {$v$};
\node at (0,-1.95) {$(b)\ \Gamma_{7,3}$};
\end{scope}
\end{tikzpicture}
\caption{Small examples of the two constructions. Red edges are negative and black edges are positive.}
\label{fig:examples}
\end{figure}
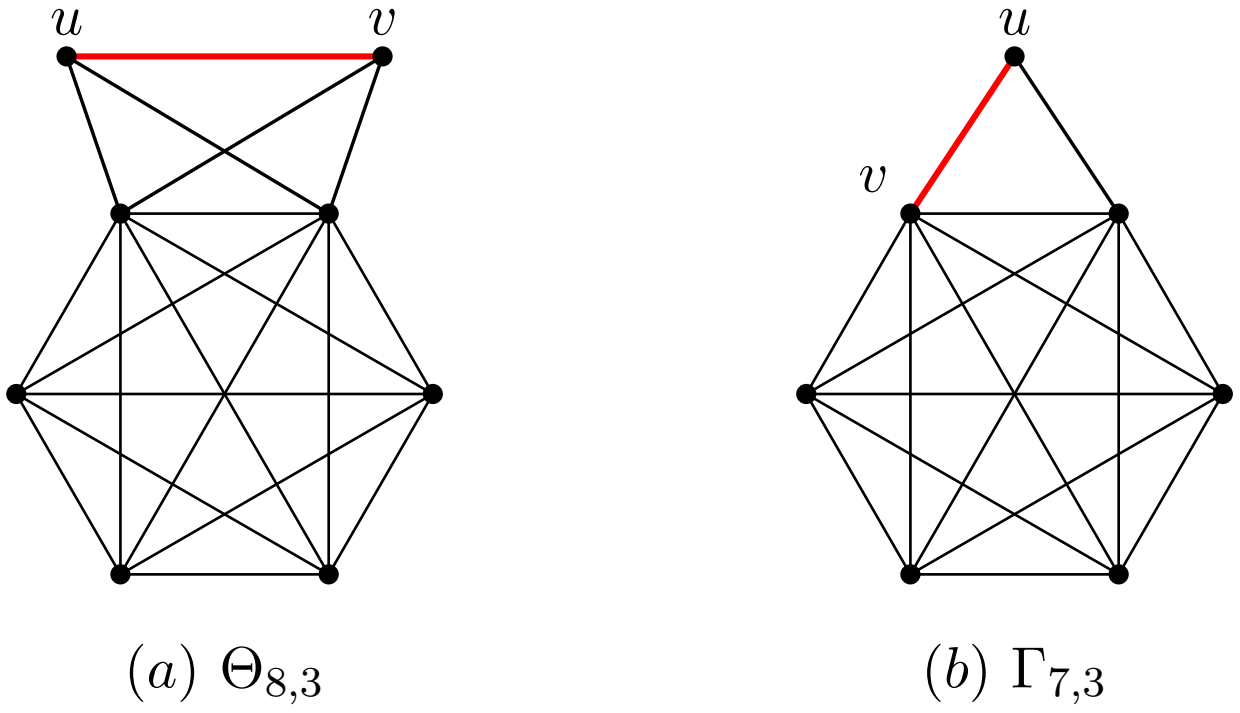

We first define the two extremal constructions. For $n\geq5$ and $2\leq t\leq n-1$, let $\Theta_{n,t}$ be obtained from $(K_{n-2},+)$ by adding two vertices $u,v$, joining them by a negative edge, and joining each of them positively to the same $t-1$ vertices of the clique. For $3\leq s\leq n$, let $\Gamma_{n,s}$ be obtained from $(K_{n-1},+)$ by adding a new vertex $u$ incident with one negative edge and $s-2$ positive edges to distinct clique vertices. For $t=2$, the first construction is the extremal graph in \cite{WangLin}. The second construction occurs in \cite{XZ,QinLiK33}. Figure~\ref{fig:examples} illustrates both constructions.

%The graph $\Gamma_{n,t}$ proposed in the withdrawn preprint~\cite[Theorem~1.1]{LinK2t} is not $\KK_{2,t}^-$-free for $3\leq t\leq n-2$: the negative neighbor and any positive neighbor of the added vertex have $n-2$ common neighbors, through which there are two-edge paths of opposite signs. We establish the extremal bound independently of the withdrawn result.

Our first result determines the maximum index for $s=2$ without a lower bound on $n$ depending on $t$.
\begin{theorem}\label{thm:two}
Let $n\geq5$ and $t\geq2$ be integers, and put $k=\min\{t-1,n-2\}$. If $\Gamma$ is a $\KK_{2,t}^-$-free unbalanced signed graph of order $n$, then
\[
 \lambda_1(\Gamma)\leq\lambda_1(\Theta_{n,k+1}),
\]
with equality if and only if $\Gamma$ is switching isomorphic to $\Theta_{n,k+1}$. The index of $\Theta_{n,k+1}$ is the largest real root of
\begin{equation}\label{eq:poly}
 (z+1)^2(z-n+3)-2k(z-n+k+3)=0.
\end{equation}
\end{theorem}

When $t=2$, Theorem~\ref{thm:two} recovers the result of Wang and Lin \cite{WangLin}. When $t\geq n-1$, the forbidden graph has more than $n$ vertices, so the problem is unrestricted; the extremal graph is the complete signed graph with exactly one negative edge, consistent with the connected case in \cite{unbalancedindex}. The nontrivial parameter range addressed here is $3\leq t\leq n-2$. The proof is based on a local bound involving only the common neighborhoods of two opposite pairs on a negative $4$-cycle. The local nature of the argument also yields a sharp spectral condition under which every negative $4$-cycle is contained in an unbalanced signed $K_{2,t}$ (see Corollary~\ref{cor:extension}).

For larger $s$ we obtain the following result.
\begin{theorem}\label{thm:large}
Let $n,s,t$ be integers with $3\leq s\leq t$ and $n\geq2s+2t-6$. If $\Gamma$ is a $\KK_{s,t}^-$-free unbalanced signed graph of order $n$, then
\[
\lambda_1(\Gamma)\leq\lambda_1(\Gamma_{n,s}),
\]
with equality if and only if $\Gamma$ is switching isomorphic to $\Gamma_{n,s}$.
\end{theorem}

Theorem~\ref{thm:large} extends the result of Qin and Li \cite{QinLiK33} for $s=t=3$ and also covers $n=6$ in that case. In contrast to Theorem~\ref{thm:two}, the extremal graph in Theorem~\ref{thm:large} depends only on $n$ and $s$, not on $t$. The two proofs use different ways to exploit a nonnegative index eigenvector after switching: a local comparison on four vertices when $s=2$, and a missing-edge bound followed by an embedding argument when $s\geq3$.
%\Needspace{11\baselineskip}
\section{Proof of Theorem~\ref{thm:two}}

We first recall two standard facts on switching, used in both proofs.

\begin{lemma}[\cite{SGX,Stan}]\label{lem:nonnegative}
Let $\Gamma$ be a signed graph. Then there exists a signed graph $\Gamma'$ switching equivalent to $\Gamma$ such that $A(\Gamma')$ has a nonnegative eigenvector corresponding to $\lambda_1(\Gamma')$.
\end{lemma}

\begin{lemma}[{\cite[Proposition~3.2]{treepositive}}]\label{lem:cycles}
Two signatures on a fixed underlying graph are switching equivalent if and only if their positive cycles coincide.
\end{lemma}

By Lemma~\ref{lem:cycles}, switching preserves unbalancedness and the $\KK_{s,t}^-$-free property. Since switching also preserves the spectrum, Lemma~\ref{lem:nonnegative} allows us to work with a switching-equivalent extremal signed graph with a nonnegative unit eigenvector corresponding to its index.

For a graph $G$ and a vertex $v$, denote its neighborhood and degree by $N_G(v)$ and $d_G(v)$, respectively. Write $e(G)$ for the number of edges and $\Delta(G)$ for the maximum degree of $G$. Recall that every cycle in $K_{2,t}$ has length four. If $abcda$ is a negative $4$-cycle in a $\KK_{2,t}^-$-free signed graph, then
\begin{equation}\label{two:eq:codegree}
 |N_G(a)\cap N_G(c)|\leq t-1,\qquad
 |N_G(b)\cap N_G(d)|\leq t-1.
\end{equation}
Indeed, if $a,c$ have at least $t$ common neighbors, choose $t$ of them including $b,d$. The edges between $\{a,c\}$ and these vertices form a copy of $K_{2,t}$ containing the negative $4$-cycle, a contradiction. The argument for $b,d$ is the same.

\begin{proof}[\bf Proof of Theorem~\ref{thm:two}]
Let $k=\min\{t-1,n-2\}$ and write $\mu_j=\lambda_1(\Theta_{n,j+1})$ for $1\leq j\leq n-2$.

\begin{claim}\label{two:cl:candidate}
$\Theta_{n,k+1}$ is a $\KK_{2,t}^-$-free unbalanced signed graph, and $\mu_k>n-3$.
\end{claim}
Let $S$ be the common positive neighborhood of the two vertices $u,v$ joined by the unique negative edge in $\Theta_{n,k+1}$. Since $|S|=k\geq1$, any vertex of $S$ forms a negative triangle with $u,v$. Thus the graph is unbalanced.

If there is a negative $4$-cycle, it must contain $uv$, and its other two vertices belong to $S$. For each $a\in S$, the common neighbors of $u,a$ are precisely $v$ and the vertices of $S\setminus\{a\}$. The analogous statement holds for $v,a$. Consequently, both opposite pairs on every negative $4$-cycle have exactly $k<t$ common neighbors. An unbalanced signed $K_{2,t}$ must contain a negative $4$-cycle whose opposite pairs include the two vertices in the part of size two, which have at least $t$ common neighbors. This is impossible.

The all-positive clique of order $n-2$ gives $\mu_k\geq n-3$ by interlacing. The unit vector that is constant and positive on the clique and zero at $u,v$ has Rayleigh quotient $n-3$, but is not an eigenvector because $S\ne\emptyset$. Hence $\mu_k>n-3$.

For each $1\leq j\leq n-2$, write $u,v$ for the endpoints of the negative edge of $\Theta_{n,j+1}$, let $S$ be their common positive neighborhood, and put $R=V(\Theta_{n,j+1})\setminus(\{u,v\}\cup S)$. Thus $|S|=j$ and $|R|=n-j-2$.

\begin{claim}\label{two:cl:spectrum}
For each $1\leq j\leq n-2$, the index $\mu_j$ is simple and is the largest real root of
\[
 (z+1)^2(z-n+3)-2j(z-n+j+3)=0.
\]
It admits a positive eigenvector constant on each of $\{u,v\}$, $S$ and $R$, with respective coordinates $y,p,q$ (the last coordinate is omitted when $R=\emptyset$). Moreover, $p>y$, and $p>q$ whenever $R\ne\emptyset$. Finally, $\mu_{j+1}>\mu_j$ for $j<n-2$.
\end{claim}
Now, we derive the formula independently for all $1\leq j\leq n-2$ and establish the eigenvector properties needed below. Put $r=n-2-j$. If $r>0$, the partition $\{u,v\},S,R$ of $\Theta_{n,j+1}$ is equitable, with quotient matrix
\[
 Q=\begin{pmatrix}-1&j&0\\2&j-1&r\\0&j&r-1\end{pmatrix}.
\]
The subspace of vectors constant on each part is invariant under $A(\Theta_{n,j+1})$, and its orthogonal complement is the direct sum of the subspaces of vectors supported on individual parts and summing to zero there. On the latter subspaces, the matrix acts as multiplication by $1$ on the pair $\{u,v\}$ and by $-1$ on $S$ and $R$ (with a zero-dimensional subspace for a singleton). If $r=0$, the equitable partition has two parts and its quotient matrix $Q$ is obtained by deleting the last row and column of the displayed matrix. The Rayleigh argument in Claim~\ref{two:cl:candidate} applies to every $1\leq j\leq n-2$ and gives $\mu_j>n-3\geq2$. Thus the index comes from $Q$. As $Q+I$ is nonnegative and irreducible, the Perron--Frobenius theorem gives simplicity and a positive eigenvector, which lifts to the stated vector on the graph.

For $r>0$, direct calculation yields
\[
 \det(zI-Q)=(z+1)^2(z-n+3)-2j(z-r+1).
\]
For $r=0$, the same expression is $(z+1)\det(zI-Q)$, so its largest root is still $\mu_j$. This proves the polynomial assertion.

The eigenvalue equation gives $(\mu_j+1)y=jp$. Since $\mu_j+1>n-2\geq j$, we have $p>y$. If $r>0$, subtracting the equations at a vertex of $S$ and a vertex of $R$ gives $(\mu_j+1)(p-q)=2y>0$. Thus $p>q$. Adding positive edges from both $u,v$ to a vertex of $R$ produces $\Theta_{n,j+2}$ when $r>0$. Evaluating its Rayleigh quotient at the positive unit eigenvector for $\mu_j$ gives a strict increase of the index. Hence $\mu_{j+1}>\mu_j$.

Now let $\Gamma=(G,\sigma)$ have maximum index among the $\KK_{2,t}^-$-free unbalanced signed graphs of order $n$. Such a graph exists by Claim~\ref{two:cl:candidate} and finiteness. Put $\lambda=\lambda_1(\Gamma)$. By Claim~\ref{two:cl:candidate}, $\lambda\geq\mu_k$.

If $k=1$, then $t=2$ and $\KK_{2,2}^-$-freeness is exactly the absence of a negative $4$-cycle. The assertion, including equality, follows from the theorem of Wang and Lin~\cite{WangLin}. Henceforth assume $k\geq2$.

Since $\lambda\geq\mu_k>\mu_1$ by Claim~\ref{two:cl:spectrum}, the theorem of Wang and Lin~\cite{WangLin} guarantees that $\Gamma$ contains a negative $4$-cycle.

By Lemmas~\ref{lem:nonnegative} and \ref{lem:cycles}, we may replace $\Gamma$ by a switching-equivalent extremal signed graph, still denoted by $\Gamma$, with a nonnegative unit eigenvector $x=(x_i)_{i\in V(G)}$ corresponding to $\lambda$. Fix a negative $4$-cycle $abcda$. Relabel its vertices within the opposite pairs if necessary so that
\begin{equation}\label{two:eq:order}
 x_a\geq x_c,\qquad x_b\geq x_d.
\end{equation}
Let $U=\{a,b,c,d\}$ and $W=V(G)\setminus U$. Put
\[
 D_{ac}=N_G(a)\cap N_G(c)\cap W,\qquad
 D_{bd}=N_G(b)\cap N_G(d)\cap W.
\]
By \eqref{two:eq:codegree} and $|N_G(i)\cap N_G(j)|\leq n-2$, each of $D_{ac},D_{bd}$ has at most $k-2$ vertices. Choose $T\subseteq W$ of size $k-2$ with the largest coordinates of $x$ (ties may be broken arbitrarily). Then
\begin{equation}\label{two:eq:top}
 \sum_{w\in D_{ac}}x_w\leq\sum_{w\in T}x_w,\qquad
 \sum_{w\in D_{bd}}x_w\leq\sum_{w\in T}x_w.
\end{equation}

Construct a signed graph $\Gamma'$ on $V(G)$ as follows. Make $W\cup\{a,b\}$ an all-positive clique, join $c,d$ by a negative edge, and join each of $c,d$ positively to precisely the vertices in $T\cup\{a,b\}$. Thus $\Gamma'\cong\Theta_{n,k+1}$.

\begin{claim}\label{two:cl:compare}
$x^{\mathsf T}A(\Gamma)x\leq x^{\mathsf T}A(\Gamma')x$.
\end{claim}
Write $a_{ij}$ and $a'_{ij}$ for the entries of $A(\Gamma)$ and $A(\Gamma')$, respectively. We compare the contributions to the quadratic forms from three sets of unordered vertex pairs.

First, among the four edges of the negative cycle at least one is negative. By \eqref{two:eq:order}, $x_cx_d$ is a smallest coordinate product on the cycle. Hence
\begin{align*}
 &a_{ab}x_ax_b+a_{bc}x_bx_c+a_{cd}x_cx_d+a_{da}x_dx_a\\
 &\qquad\leq x_ax_b+x_bx_c-x_cx_d+x_dx_a.
\end{align*}
The two diagonals $ac,bd$ have coefficients at most $1$ in $A(\Gamma)$ and both are positive edges in $\Gamma'$. Therefore
\begin{equation}\label{two:eq:inside}
 \sum_{\{i,j\}\subseteq U}a_{ij}x_ix_j
 \leq\sum_{\{i,j\}\subseteq U}a'_{ij}x_ix_j.
\end{equation}
Second, every pair in $W$ is a positive edge in $\Gamma'$. Since $x\geq0$, we have
\begin{equation}\label{two:eq:outside}
 \sum_{\{i,j\}\subseteq W}a_{ij}x_ix_j
 \leq\sum_{\{i,j\}\subseteq W}a'_{ij}x_ix_j.
\end{equation}
Finally, for $w\in D_{ac}$ the contribution of $aw,cw$ is at most $(x_a+x_c)x_w$. For $w\notin D_{ac}$ at most one of these edges exists, so the contribution is at most $x_ax_w$. By \eqref{two:eq:top},
\begin{align}
 \sum_{w\in W}(a_{aw}x_a+a_{cw}x_c)x_w
 &\leq x_a\sum_{w\in W}x_w+x_c\sum_{w\in D_{ac}}x_w\notag\\
 &\leq x_a\sum_{w\in W}x_w+x_c\sum_{w\in T}x_w.\label{two:eq:ac}
\end{align}
The last expression is exactly the contribution of the pairs between $\{a,c\}$ and $W$ in $\Gamma'$. Similarly,
\begin{align}
 \sum_{w\in W}(a_{bw}x_b+a_{dw}x_d)x_w
 &\leq x_b\sum_{w\in W}x_w+x_d\sum_{w\in D_{bd}}x_w\notag\\
 &\leq x_b\sum_{w\in W}x_w+x_d\sum_{w\in T}x_w.\label{two:eq:bd}
\end{align}
Combining these four estimates and noting that each unordered pair contributes twice in a quadratic form, we obtain the claim.

By the Rayleigh principle and Claim~\ref{two:cl:compare},
\begin{equation}\label{two:eq:rayleigh}
 \mu_k\leq\lambda=x^{\mathsf T}A(\Gamma)x
 \leq x^{\mathsf T}A(\Gamma')x\leq\mu_k.
\end{equation}
Thus all inequalities are equalities, and $x$ is also a unit eigenvector of $A(\Gamma')$ for $\mu_k$.

\begin{claim}\label{two:cl:equality}
$\Gamma=\Gamma'$ as signed graphs on the switched vertex set.
\end{claim}
By Claim~\ref{two:cl:spectrum}, $x$ is strictly positive and for some $p>y>0$,
\[
 x_a=x_b=p,\quad x_c=x_d=y,\quad x_w=p\quad(w\in T).
\]
If $W\setminus T\ne\emptyset$, then $x_w=q$ for all $w\in W\setminus T$, where $0<q<p$.

Equality in \eqref{two:eq:outside} forces every pair in $W$ to be a positive edge of $\Gamma$. Equality in \eqref{two:eq:inside} forces $ac,bd$ to be positive edges. The four cycle products are $p^2,py,y^2,py$. The loss from an all-positive cycle in the quadratic-form sum over unordered pairs is twice the sum of the products on its negative edges. Since $y^2$ is the unique smallest product and all products are positive, equality in the cycle estimate forces $cd$ to be the only negative edge of the cycle. Hence $\Gamma$ and $\Gamma'$ agree within $U$ and within $W$.

Equality in \eqref{two:eq:ac}, together with $x_c>0$, implies
\[
 \sum_{w\in D_{ac}}x_w=\sum_{w\in T}x_w.
\]
Since $|D_{ac}|\leq|T|$, all coordinates on $W$ are positive, and the coordinates on $T$ are strictly larger than those on $W\setminus T$ whenever both sets are nonempty, it follows that $D_{ac}=T$. This conclusion also holds if $T=\emptyset$ or $T=W$.

For $w\in T$, equality in the first inequality of \eqref{two:eq:ac} forces $aw,cw$ to be positive. For $w\in W\setminus T$, since $x_a>x_c>0$, equality is possible only if $aw$ is positive and $cw$ is absent. Applying the same argument to \eqref{two:eq:bd} yields $D_{bd}=T$, with $bw,dw$ positive on $T$ and only $bw$ positive on $W\setminus T$ (where $dw$ is absent). Thus the two signed graphs agree on every pair, proving the claim.

By Claim~\ref{two:cl:equality}, every maximizer is switching isomorphic to $\Theta_{n,k+1}$. Conversely, Claim~\ref{two:cl:candidate} gives admissibility, and switching isomorphism preserves the index. The formula for the index is given by Claim~\ref{two:cl:spectrum}. This completes the proof.
\end{proof}

The comparison in Claim~\ref{two:cl:compare} uses only a negative $4$-cycle with both opposite pairs having at most $k$ common neighbors. In particular, the same comparison applies to a signed graph that is not necessarily $\KK_{2,t}^-$-free. This yields the following consequence.
\begin{corollary}\label{cor:extension}
Let $n\geq5$ and $3\leq t\leq n-2$. If an unbalanced signed graph $\Gamma$ of order $n$ satisfies $\lambda_1(\Gamma)>\lambda_1(\Theta_{n,t})$, then $\Gamma$ contains a negative $4$-cycle, and every negative $4$-cycle in $\Gamma$ is contained in an unbalanced signed $K_{2,t}$.
\end{corollary}
\begin{proof}[\bf Proof.]
The absence of a negative $4$-cycle would give $\lambda_1(\Gamma)\leq\lambda_1(\Theta_{n,2})<\lambda_1(\Theta_{n,t})$ by Wang and Lin~\cite{WangLin} and Claim~\ref{two:cl:spectrum}. Fix any negative $4$-cycle. By Lemmas~\ref{lem:nonnegative} and \ref{lem:cycles}, switch $\Gamma$ to obtain a nonnegative unit index eigenvector without changing the sign of the chosen cycle or the underlying graph. If both opposite pairs had at most $t-1$ common neighbors, we could perform exactly the construction preceding Claim~\ref{two:cl:compare} with $k=t-1$. The estimates in that claim depend only on these two neighborhood bounds and nonnegativity of the vector, not on extremality or global $\KK_{2,t}^-$-freeness. The Rayleigh principle would then give $\lambda_1(\Gamma)\leq\lambda_1(\Theta_{n,t})$, a contradiction. Thus one opposite pair has at least $t$ common neighbors. Choosing $t$ of them, including the other two cycle vertices, produces the required unbalanced signed $K_{2,t}$.
\end{proof}

The bound in Corollary~\ref{cor:extension} is sharp: for $3\leq t\leq n-2$, the graph $\Theta_{n,t}$ contains a negative $4$-cycle but is $\KK_{2,t}^-$-free by Claim~\ref{two:cl:candidate}.

For $s=2$, the extremal index need not be below $n-2$ when $t$ is large. The following observation describes the exact comparison.
\begin{corollary}\label{cor:comparison}
Let $n\geq5$, $t\geq2$, and $k=\min\{t-1,n-2\}$. Write $\mu=\lambda_1(\Theta_{n,k+1})$. Then $\mu>n-3$, and
\[
\begin{array}{lll}
\mu<n-2&\text{if}&2k(k+1)<(n-1)^2,\\
\mu=n-2&\text{if}&2k(k+1)=(n-1)^2,\\
\mu>n-2&\text{if}&2k(k+1)>(n-1)^2.
\end{array}
\]
\end{corollary}
\begin{proof}
Let $p(z)$ be the polynomial in \eqref{eq:poly}. By Claim~\ref{two:cl:candidate}, $\mu>n-3$. For $z>n-3$,
\[
p'(z)=(z+1)^2+2(z+1)(z-n+3)-2k>0,
\]
since $(n-2)^2\geq2(n-2)\geq2k$ for $n\geq5$. Also $p(n-2)=(n-1)^2-2k(k+1)$. The three assertions follow from strict monotonicity and $p(\mu)=0$.
\end{proof}

\section{Proof of Theorem~\ref{thm:large}}\label{sec:common}
For a signed graph $\Gamma=(G,\sigma)$, write $N^-(i)$ for the set of negative neighbors of vertex $i$. We use $F=\overline G$ for the complement of its underlying graph.

\begin{proof}[\bf Proof of Theorem~\ref{thm:large}]

\begin{claim}\label{large:cl:candidate}
The signed graph $\Gamma_{n,s}$ is unbalanced and $\KK_{s,t}^-$-free, and $\lambda_1(\Gamma_{n,s})\geq n-2$.
\end{claim}
Let $u$ be the new vertex of $\Gamma_{n,s}$. Since $s\geq3$, the vertex $u$ has at least one positive neighbor. This neighbor and its negative neighbor are joined by a positive edge in the clique, so together with $u$ they form a negative triangle. Thus $\Gamma_{n,s}$ is unbalanced. Since $u$ has degree $s-1<\delta(K_{s,t})=s$, no copy of $K_{s,t}$ contains $u$. Every such copy is therefore all-positive, so $\Gamma_{n,s}$ is $\KK_{s,t}^-$-free. By interlacing with $(K_{n-1},+)$, we have $\lambda_1(\Gamma_{n,s})\geq n-2$.

By Claim~\ref{large:cl:candidate}, the admissible family is nonempty. Since there are only finitely many signed graphs on a fixed set of $n$ vertices, a maximizer exists. Let $\Gamma=(G,\sigma)$ be an arbitrary $\KK_{s,t}^-$-free unbalanced signed graph of order $n$ with maximum index. By Claim~\ref{large:cl:candidate},
\begin{equation}\label{large:eq:lower}
\lambda:=\lambda_1(\Gamma)\geq\lambda_1(\Gamma_{n,s})\geq n-2.
\end{equation}
By Lemmas~\ref{lem:nonnegative} and \ref{lem:cycles}, we may assume that the extremal graph $\Gamma$ has a nonnegative unit index eigenvector $x=(x_i)_{i\in V(G)}$. Put
\[
y_i=\frac{(\lambda+1)x_i}{\sum_j x_j}\qquad (i\in V(G)).
\]
The denominator is positive because $x$ is a nonnegative unit vector. The eigenvalue equation, together with $\sum_j y_j=\lambda+1$, gives
\begin{equation}\label{eq:common-local}
(\lambda+1)(1-y_i)=\sum_{j\in N_F(i)}y_j+2\sum_{j\in N^-(i)}y_j.
\end{equation}
The terms on the right are nonnegative, so $0\leq y_i\leq1$ for each $i$. Since $\lambda\geq n-2$, we obtain
\begin{equation}\label{large:eq:sum}
\sum_i(1-y_i)=n-\lambda-1\leq1.
\end{equation}

\begin{claim}\label{large:cl:perturb}
The vector $x$ has at most one zero component. Adding a positive edge between nonadjacent vertices of the switched graph $\Gamma$, or deleting a negative edge of $\Gamma$, strictly increases its index.
\end{claim}
The edge perturbation argument below is standard; see, e.g., \cite{Stan,BrunettiStanic}. If two components of $x$ were zero, the corresponding two values of $y_i$ would be zero, contrary to \eqref{large:eq:sum}. Now let $\Gamma'$ be obtained by either of the stated operations on a pair of distinct vertices $i,j$. By the Rayleigh principle,
\[
\lambda_1(\Gamma')\geq x^\top A(\Gamma')x=\lambda+2x_ix_j\geq\lambda.
\]
If $\lambda_1(\Gamma')=\lambda$, both inequalities are equalities, so $x$ attains the maximum Rayleigh quotient for $A(\Gamma')$. Hence $A(\Gamma')x=\lambda x=A(\Gamma)x$. Comparing the equations at $i$ and $j$ yields $x_j=x_i=0$, a contradiction. Thus $\lambda_1(\Gamma')>\lambda$.

\begin{claim}\label{large:cl:negative}
The switched signed graph $\Gamma$ contains exactly one negative edge.
\end{claim}
First, we show that every negative edge lies in a triangle whose other two edges are positive. Let $uv$ be a negative edge and suppose that $u$ and $v$ have no common positive neighbor. For each $w\notin\{u,v\}$, at least one of $uw$ and $vw$ is missing or negative. Adding \eqref{eq:common-local} for $u$ and $v$, we obtain
\begin{align*}
(\lambda+1)(2-y_u-y_v)
&\geq 2(y_u+y_v)+\sum_{w\notin\{u,v\}}y_w\\
&=\lambda+1+y_u+y_v.
\end{align*}
By \eqref{large:eq:sum}, $2-y_u-y_v\leq1$ and $y_u+y_v\geq1$. Consequently, $\lambda+1\geq\lambda+2$, a contradiction.

Since $\Gamma$ is unbalanced, it has a negative edge, say $uv$. By the preceding argument, there is a negative triangle containing $uv$ and no other negative edge. If $\Gamma$ contains another negative edge, deleting that edge preserves the triangle and cannot create a forbidden signed subgraph. By Claim~\ref{large:cl:perturb}, the resulting graph has larger index, contrary to extremality. Hence $uv$ is the unique negative edge.

Let $m=e(F)$ and
\[
M=\max\{\Delta(F),d_F(u)+2,d_F(v)+2\}.
\]

\begin{claim}\label{large:cl:missing}
The number of missing edges satisfies
\begin{equation}\label{large:eq:missing}
m\leq\frac{n+M-5}{2}.
\end{equation}
\end{claim}
Since $uv$ is the unique negative edge, summing \eqref{eq:common-local} over all vertices gives
\[
(\lambda+1)\sum_i(1-y_i)=\sum_i d_F(i)y_i+2y_u+2y_v.
\]
Therefore,
\begin{align*}
2m+4
&=\sum_i d_F(i)y_i+2y_u+2y_v\\
&\quad+\sum_i d_F(i)(1-y_i)+2(1-y_u)+2(1-y_v)\\
&\leq (\lambda+1+M)\sum_i(1-y_i)\\
&=(\lambda+1+M)(n-\lambda-1)\\
&\leq n+M-1.
\end{align*}
For the last inequality, observe that
\[
 n+M-1-(\lambda+1+M)(n-\lambda-1)
 =(\lambda+2-n)(\lambda+M)\geq0
\]
by \eqref{large:eq:lower}. This proves \eqref{large:eq:missing}.

Put $h=s+t$. We next show that at least one endpoint of $uv$ has degree at most $s-1$. Since every edge of $K_{s,t}$ belongs to a $4$-cycle, any copy of $K_{s,t}$ in $G$ containing $uv$ would be unbalanced with the inherited signs. Thus no such copy exists.

\begin{claim}\label{large:cl:degree}
$\min\{d_G(u),d_G(v)\}\leq s-1$.
\end{claim}
We first show that $d_F(w)<M$ for every $w\notin\{u,v\}$. Suppose that $d_F(w)=M$ for some such vertex $w$. Since $e(F-w)=m-M$ and $uv\notin E(F)$, we can choose a set $T\subseteq V(G)\setminus\{u,v,w\}$ with $|T|\leq m-M$ that meets every edge of $F-w$. Indeed, choose one endpoint different from $u,v$ of each edge of $F-w$. Thus $G-(T\cup\{w\})$ is a complete graph containing $u,v$, of order at least
\[
n-1-(m-M)\geq\frac{n+M+3}{2}\geq\frac{n+5}{2}\geq h-\frac12.
\]
As its order is an integer, this complete graph has at least $h$ vertices. Choosing $h$ of them including $u,v$ and putting $u$ and $v$ in different parts gives a copy of $K_{s,t}$ containing $uv$, a contradiction.

Hence $M=\max\{d_F(u)+2,d_F(v)+2\}$. Interchanging $u$ and $v$ if necessary, we may assume that $M=d_F(u)+2$, so $d_G(u)\leq d_G(v)$. Suppose that $d_G(u)\geq s$, and put $d=d_G(u)$. By \eqref{large:eq:missing},
\begin{equation}\label{large:eq:delete}
e(F-u)=m-d_F(u)\leq\frac{d-2}{2}.
\end{equation}

In fact, inequality \eqref{large:eq:delete} is strict. Otherwise, $m=(n+M-5)/2$, so all inequalities in the proof of Claim~\ref{large:cl:missing} are equalities. The last inequality forces $\lambda=n-2$. Equality in the weighted sum of the deficits gives
\[
(M-d_F(i))(1-y_i)=0\qquad(i\notin\{u,v\}).
\]
Since $d_F(i)<M$ for $i\notin\{u,v\}$, we have $y_i=1$ for all these vertices. If $F$ has an edge $pq$ with $p,q\notin\{u,v\}$, then \eqref{eq:common-local} at $p$ gives $0\geq y_q=1$, a contradiction. Thus every edge of $F$ is incident with $u$ or $v$. Since $m=(n+M-5)/2>0$ and $uv\notin E(F)$, there is an edge $iw\in E(F)$ with $i\in\{u,v\}$ and $w\notin\{u,v\}$. By \eqref{eq:common-local} at $w$, we have $0\geq y_i$, so $y_i=0$. By \eqref{large:eq:sum}, every other coordinate is $1$. Applying \eqref{eq:common-local} at $i$ now gives
\[
n-1=\lambda+1=d_F(i)+2,
\]
which implies $d_G(i)=2$, contradicting $d_G(v)\geq d_G(u)\geq s\geq3$. Therefore $e(F-u)<(d-2)/2$.

\smallskip\noindent\textbf{Case 1.} $d\leq n-2$.

Since $n\geq2h-6$, we have
\[
e(F-u)<\frac{d-2}{2}\leq\frac{n-4}{2}\leq n-h+1.
\]
By integrality, $e(F-u)\leq n-h$. Choose a set $U\subseteq N_G(u)$ of size $s$ containing $v$. Among the $n-s-1$ vertices outside $U\cup\{u\}$, at most $e(F-u)$ are nonadjacent to at least one vertex of $U$: each such vertex is incident with a distinct missing edge between $U$ and its complement outside $u$. Consequently, at least
\[
n-s-1-e(F-u)\geq t-1
\]
vertices outside $U\cup\{u\}$ are adjacent to every vertex of $U$. Together with $u$, any $t-1$ of these vertices form the other part of a copy of $K_{s,t}$ containing $uv$, a contradiction.

\smallskip\noindent\textbf{Case 2.} $d=n-1$.

Since $d_F(u)=0$ and $M=2$, we also have $d_F(v)=0$. Thus both $u,v$ are isolated in $F$. By \eqref{large:eq:missing} and $n\geq2h-6$,
\[
m\leq\frac{n-3}{2}\leq n-h+\frac32.
\]
As $m$ is an integer, $m\leq n-h+1$. If $m=0$, then $G$ is complete and contains a copy of $K_{s,t}$ through $uv$, a contradiction. If $m\geq1$, choose an edge $pq$ of $F$. Delete a set of at most $m-1$ vertices meeting every edge of $F$ except possibly $pq$. Since $u,v$ are isolated in $F$, neither is deleted. At least $n-(m-1)\geq h$ vertices remain, and their only possible missing edge is $pq$.

Choose $h$ remaining vertices including $u,v$ and partition them into two sets of sizes $s$ and $t$, with $v$ in the first and $u$ in the second. If both $p,q$ are chosen, place them in the first set with $v$; this is possible since $s\geq3$. All edges between the two sets are present, including $uv$. This again yields a copy of $K_{s,t}$ containing $uv$, a contradiction.

Both cases lead to contradictions, proving the claim.

Relabel the endpoints of $uv$, if necessary, so that $d_G(u)\leq s-1$.

\begin{claim}\label{large:cl:structure}
$\Gamma-u\cong(K_{n-1},+)$ and $d_G(u)=s-1$.
\end{claim}
Observe that adding positive edges to $\Gamma$ preserves unbalancedness. If the degree of $u$ remains at most $s-1$, the resulting signed graph is also $\KK_{s,t}^-$-free: no copy of $K_{s,t}$ can contain $u$, and all edges not incident with $u$ are positive.

Suppose that $i,j$ are nonadjacent vertices of $G-u$. Adding the positive edge $ij$ leaves the degree of $u$ unchanged and hence preserves admissibility. By Claim~\ref{large:cl:perturb}, the new graph has larger index, contradicting extremality. Therefore $G-u$ is complete, and since $uv$ is the only negative edge, $\Gamma-u\cong(K_{n-1},+)$.

If $d_G(u)\leq s-2$, choose a nonneighbor $w$ of $u$ and add the positive edge $uw$. The new degree of $u$ is still at most $s-1$, so the resulting graph remains admissible. Again Claim~\ref{large:cl:perturb} gives a strictly larger index, a contradiction. Thus $d_G(u)=s-1$.

By Claims~\ref{large:cl:negative} and \ref{large:cl:structure}, the switched representative of $\Gamma$ is isomorphic to $\Gamma_{n,s}$. Since $\Gamma$ was an arbitrary maximizer, this proves the upper bound and the necessity of the equality condition. Conversely, Claim~\ref{large:cl:candidate} and switching invariance show that every signed graph switching isomorphic to $\Gamma_{n,s}$ attains equality.
\end{proof}

Note that $\Gamma_{n,s}$ is isomorphic to the signed graph $\dot{G}^{n-s,0,\ldots,0}$ considered by Xiong and Hou~\cite{XZ}. Combining their index formula \cite[Proposition~1.11]{XZ} with Theorem~\ref{thm:large}, we obtain the following corollary.
\begin{corollary}\label{cor:large}
Under the hypotheses of Theorem~\ref{thm:large}, the maximum index is the largest real root of
\[
f_{n,s}(z)=(z-n+2)(z^2+z-s+1)-(s-3)^2.
\]
It is equal to $n-2$ if $s=3$ and is strictly larger than $n-2$ if $s\geq4$.
\end{corollary}
\medskip
\noindent\textbf{Remark.}
The order condition $n\geq 2s+2t-6$ in
Theorem~\ref{thm:large} cannot be uniformly
weakened to $n\geq 2s+2t-7$.
To see this, take $(s,t,n)=(3,4,7)$ and let
$H=\Theta_{7,5}$, that is, the signed graph
obtained from $(K_7,+)$ by deleting the edges
$uw$ and $vw$ and changing the sign of $uv$
to negative.

Suppose that $H$ contains an unbalanced signed
$K_{3,4}$. Since $uv$ is the unique negative
edge of $H$, the vertices $u$ and $v$ must
belong to different partite sets.
However, $w$ is adjacent to neither $u$ nor
$v$, and hence cannot belong to either
partite set, a contradiction.
Thus $H$ is $\mathcal{K}_{3,4}^{-}$-free.

Let $x$ be the vector taking the value $2$ at
$u,v,w$ and the value $3$ at the remaining
four vertices.
By the Rayleigh principle,
\[
\lambda_1(H)\geq
\frac{x^\top A(H)x}{x^\top x}
=\frac{61}{12}
>5=\lambda_1(\Gamma_{7,3}).
\]
Since $7=2s+2t-7$ for $(s,t)=(3,4)$,
the assertion follows.

\section*{Declaration of generative AI in the manuscript preparation process}
The main proof ideas and overall strategies were developed by the authors. ChatGPT (OpenAI) was used to assist with literature searches, the organization of proofs, language editing, and \LaTeX{} typesetting. The author is responsible for critically reviewing and revising all AI-assisted content, independently verifying the mathematical statements and proofs, and checking the references. The author takes full responsibility for the content of this paper.
% Before submission, the author must complete the independent verification of all mathematical statements, proofs and references, confirm this declaration, and supply any applicable funding and competing-interest information. Once verified, the author may state that these checks have been completed.

\end{document}